\documentclass[11pt]{amsart}

\usepackage{amsmath,amssymb,amsthm}
\usepackage{booktabs}
\usepackage{hyperref}
\hypersetup{%
 colorlinks=true,
 linkcolor=blue,
}
\hypersetup{pdftitle={On Boyd's conjecture and the spectrum of the Mahler measure for non-reciprocal polynomials}}

\newcommand{\bG}{\mathbf{G}}
\newcommand{\bI}{\mathbf{I}}
\newcommand{\bp}{\mathbf{p}}
\newcommand{\bq}{\mathbf{q}}
\newcommand{\bu}{\mathbf{u}}
\newcommand{\bv}{\mathbf{v}}
\newcommand{\bw}{\mathbf{w}}

\newcommand{\bbQ}{\mathbb{Q}}

\newcommand{\bbZ}{\mathbb{Z}}

\DeclareMathOperator{\sgn}{sgn}
\DeclareMathOperator{\tr}{tr}

\numberwithin{equation}{section}
\numberwithin{table}{section}

\newtheorem{theorem}{Theorem}[section]
\newtheorem{conjecture}[theorem]{Conjecture}
\newtheorem{corollary}[theorem]{Corollary}
\newtheorem{lemma}[theorem]{Lemma}
\newtheorem{proposition}[theorem]{Proposition}

\theoremstyle{remark}

\begin{document}

\title[On Boyd's conjecture and the spectrum\ldots]{On Boyd's conjecture and the spectrum of the Mahler measure for non-reciprocal polynomials}

\author{Paul M Voutier}
\address{London, UK}
\email{Paul.Voutier@gmail.com}

\begin{abstract}
We prove that the smallest limit point of the set of Mahler measures of irreducible
non-reciprocal integer polynomials is $M(1+x+y)=1.38135644\ldots$, establishing
the irreducible case of a conjecture of Boyd (which, together with a strong form
of Lehmer's conjecture, implies the full Boyd conjecture). This follows from a
sharp strengthening of a conjecture of Flammang, which enables us to determine
the entire spectrum of such Mahler measures below $1.39567805\ldots$.
\end{abstract}

\maketitle

\section{Introduction and results}
\label{sec:intro}

\subsection{Background}

For a polynomial
\[
P(z) = p_{d}\prod_{i = 1}^{d}\left( z - \alpha_{i} \right) \in \bbZ[z],
\qquad p_{d} \neq 0,
\]
the \emph{Mahler measure, $M(P)$, of $P$} is defined by
\[
M(P) = \left| p_{d} \right| \prod_{i = 1}^{d} \max \left\{ 1, \left| \alpha_{i} \right| \right\}.
\]
The Mahler measure can also be defined for polynomials in several
variables (see \cite{Mahler}).

If $P \in \bbZ[z]$ is the primitive minimal polynomial of an algebraic number $\alpha$,
we also say that $M(\alpha)=M(P)$.
The Mahler measure is related to the absolute logarithmic Weil height, $h(\alpha)$, by the
formula $\log M(\alpha)=nh(\alpha)$, where $n$ is the degree of $\alpha$. Both
are very important in the study of Diophantine problems, algebraic number theory
and many related fields.

A well-known conjecture about the values of the Mahler measure arises from a question
of Lehmer \cite{Lehmer}.

\begin{conjecture}[Lehmer]
\label{conj:lehmer}
(Weak) There exists an absolute constant $c>1$ such that if $M(P) \neq 1$, then $M(P) \geq c$.

(Strong) The best possible $c$ is $M \left(
z^{10}+z^{9}-z^{7}-z^{6}-z^{5}-z^{4}-z^{3}+z+1 \right)=1.1762808\ldots$, an example known to Lehmer.
\end{conjecture}

Lehmer's polynomial is a reciprocal polynomial. That is, $P(z)=\pm z^{\deg(P)}P(1/z)$.

In this paper a non-reciprocal polynomial is assumed to have positive degree and
nonzero constant term.

Smyth \cite{Smyth} proved that for irreducible non-reciprocal polynomials $P$, we
have $M(P) \geq M\left( z^{3}-z-1 \right) = \theta_{0}=1.324717\ldots$.
It follows from Boyd \cite[p.~458, equation (16)]{Boyd} that $M(x+y+1)$ is a limit
point of the Mahler measures of non-reciprocal polynomials. Boyd made the following
conjecture (see also \cite[p.~405]{BoydMossinghoff}).

\begin{conjecture}[Boyd]
\label{conj:boyd}
The smallest limit point of $M(P)$ for non-reciprocal polynomials $P(z)$ is
$M(x+y+1)=\rho=1.381356444518\ldots$. 
\end{conjecture}

Flammang \cite[p.~232]{Flammang} made a very precise conjecture regarding the
values of the Mahler measure of irreducible non-reciprocal polynomials below
$\rho$.

\begin{conjecture}[Flammang]
\label{conj:1.2}
Let $P \in \bbZ[z]$ be a monic irreducible non-reciprocal polynomial with $M(P)<\rho$.
Suppose that $P(0), P(1) \neq 0$ and $P(z) \neq P_{1} \left( z^{m} \right)$ for
any integer $m>1$ and $P_{1} \in \bbZ[z]$. Then there exists a polynomial $C_{P}$,
either $1$ or a cyclotomic polynomial, such that $P C_{P}$ is a trinomial of the
form $z^{n} \pm z^{k} \pm 1$.
\end{conjecture}

Since $ \left| p_{d} \right|, |P(0)| \leq M(P)$, every integer polynomial with
nonzero constant term and Mahler measure less than $2$ has constant term $\pm 1$
and can be normalised to be monic.

\subsection{Results}

We prove the following sharp strengthening of Flammang's conjecture. Put
\[
P_{0}(z) = z^{7} + z^{6} + z^{5} + z^{4} - z^{2} - z - 1
\hspace*{2.0mm} \text{ and } \hspace*{2.0mm}
\mu = M\left( P_{0} \right) = 1.3956780534879\ldots.
\]

\begin{theorem}
\label{thm:flammang}
Let $P \in \bbZ[z]$ be monic, irreducible and non-reciprocal,
with $M(P) < \mu$. There exist integers
$n, k$ with $0 < k < n$ and $\varepsilon_{k}, \varepsilon_{0} \in \{-1, 1\}$
such that
\[
P(z)C_{P}(z) = z^{n} + \varepsilon_{k} z^{k} + \varepsilon_{0},
\]
where
$C_{P}(z) \in \left\{ 1, \Phi_{3}\left( z^{g} \right), \Phi_{6}\left( z^{g} \right) \right\}$,
with $g = \gcd(n, k)$.
\end{theorem}

The bound is optimal: $P_{0}$ is irreducible, non-reciprocal and does
not divide any trinomial of height~$1$ (see Section~\ref{sec:proofs}).

For a polynomial $P$ of degree $d$ with leading coefficient
$p_{d}$ and nonzero constant term, put
\begin{equation}
\label{eq:f}
f_{P}(z) = \frac{p_{d}}{P(0)}\frac{P(z)}{z^{d} P(1/z)}.
\end{equation}
Since $z^{d}P(1/z)$ is a polynomial with constant term $p_{d}$, the quotient in
\eqref{eq:f} is well defined at $z=0$ and $f_{P}(0)=1$.

In 1944, Salem \cite{Salem} and Siegel \cite{Siegel} used rational functions
similar to the one in \eqref{eq:f} to prove, respectively, that the set of
Pisot numbers is closed and that $\theta_{0}$ is its least element.
Following Smyth \cite{Smyth}, we express $f_{P}$ as a quotient of two bounded
holomorphic functions and obtain inequalities for their Taylor coefficients.

Crucial to our whole approach is the following observation. Under the hypotheses of
Theorem~\ref{thm:flammang}, we can read off a trinomial $T_{P}$ from the first two
nonzero terms of positive degree in the Taylor expansion of $f_{P}$, after replacing
$P$ by its reciprocal if necessary. The main difficulty is to prove that
$f_{P} = f_{T_{P}}$, which we do by ruling out a first differing coefficient.
This is our Proposition~\ref{prop:objective} below.
We then show that, up to sign, $T_{P}$ is the product of $P$ and cyclotomic
factors, so that $M(P) = M\left( T_{P} \right)$. This enables us, together with
the results of \cite{Voutier}, to describe the spectrum below $\mu$ in
Corollary~\ref{cor:spectrum}.

\begin{proposition}
\label{prop:objective}
Let $P \in \bbZ[z]$ be irreducible and non-reciprocal, of degree
$d \geq 1$, with $M\left( P \right) < \mu$.
For at least one of the two choices, $Q(z) = P(z)$ or $Q(z) = z^{d}P(1/z)$,
the following holds. Write
\[
f_{Q}(z) = 1 + a_{j}z^{j} + a_{k}z^{k} + a_{\ell} z^{\ell} + \cdots, \qquad 0 < j < k < \ell,
\]
where the indicated terms are the first three nonzero terms of positive
degree in the Taylor expansion of $f_{Q}$. Then $\left| a_{j} \right| = \left| a_{k} \right| = 1$, $k \neq 2j$, $\ell = j + k$,
$a_{\ell} = a_{j}a_{k}$, and, with
\begin{equation}
\label{eq:T}
T_{Q}(z) = z^{j + k} - a_{k}z^{j} - a_{j}a_{k},
\end{equation}
one has
\begin{equation}
\label{eq:objective}
f_{Q} = f_{T_{Q}}.
\end{equation}
\end{proposition}

Boyd uses $L_{0}$ to denote the set of Mahler measures of all
non-reciprocal polynomials in $\bbZ[z]$. In keeping with his notation, we will
let $L_{0}^{(I)}$ be the set of Mahler measures of irreducible non-reciprocal
polynomials in $\bbZ[z]$.

\begin{corollary}
\label{cor:spectrum}
The set $L_{0}^{(I)} \cap (1, \mu)$ consists precisely of the values of the
Mahler measure less than $\mu$ of the trinomials $z^{n} \pm z^{k} \pm 1$ with
$n > 2k > 0$ and $\gcd(n, k) = 1$. In particular, $L_{0}^{(I)} \cap (1, \rho)$
consists precisely of the following Mahler measures, with $n > 2k > 0$ and
$\gcd(n, k) = 1$ throughout:
\begin{center}
\begin{tabular}{ll}
\toprule
Mahler measure & Additional conditions\\
\midrule
$M\left( z^{n} + z^{k} + 1 \right)$ & $3 \mid (n + k)$\\
$M\left( z^{n} - z^{k} + 1 \right)$ & $n$ odd and $3 \nmid (n + k)$\\
$M\left( z^{n} - z^{k} - 1 \right)$ & $n$ even and $3 \nmid (n + k)$\\
\bottomrule
\end{tabular}
\end{center}

The smallest limit point of $L_{0}^{(I)}$ is $\rho$, and there are no
other limit points below $\mu$.
\end{corollary}

The second smallest limit point of $L_{0}^{(I)}$ appears to be
\[
M \left( 1+x+y+xy+x^{2}y \right)
=1.458359163321404\ldots,
\]
obtained as the limit, as $n \rightarrow \infty$, of the Mahler measures
of
\[
\frac{1+z+z^{n}+z^{n+1}+z^{n+2}}
{1+z+z^{2}+z^{3}+z^{4}}, \qquad n\equiv 2\pmod{5}.
\]

Lastly, we obtain the following result towards Boyd's conjecture.

\begin{corollary}
\label{cor:lehmer-boyd}
If Lehmer's conjecture (Conjecture~\ref{conj:lehmer}) holds for
$c \geq \rho/\theta_{0} = 1.042755129092\ldots$,
then Boyd's conjecture (Conjecture~\ref{conj:boyd}) holds.
\end{corollary}

\subsection{Code and Lean formalisation}
\label{subsect:lean}

Some computation was required for this work, especially in Sections~\ref{sec:first}
and \ref{sec:late}. The files used in this work are publicly available at
\url{https://github.com/PV-314/heights/tree/main/Boyd}. The PARI/GP files mentioned
below can be found in the \verb!pari! subdirectory of this URL.

In addition, a Lean 4 formalisation (using version 4.37.1) of the results in this
paper and their proofs here is available in the release archive\\
\verb!Boyd-21d-Lean-4.37.1.zip! in the \verb!lean! subdirectory of the GitHub URL
above. This was created using Codex (GPT-6.3 Astra) from OpenAI, with explicit
instructions to follow the proofs in this paper faithfully. It also contains verification
scripts and instructions (see \verb!Verify.ps1!, \verb!verify.sh! and \verb!TESTING.md!).

Computational results and results from the mathematical literature that were neither
available in mathlib nor proved in the formalisation itself were introduced as explicit
premises in Lean. There were seven such premises used in this formalisation. They
are listed in \verb!README.md! and stated precisely, with references, in \verb!PREMISES.md!
in the release. The formalisation contains no \verb!sorry! or \verb!admit! placeholders.
An independent audit of the Lean formalisation found no confirmed mathematical errors
or departures from faithfulness to the statements and proofs in this paper.

The author is very happy to help interested readers who have any questions,
problems or suggestions for the use of any of this code.

\subsection{AI usage}
\label{subsect:AI}

In addition to the use of Codex (GPT-6.3 Astra) for the above Lean formalisation,
ChatGPT (GPT-6.3 Astra) was only used for proofreading the manuscript and checking
for errors before submission. The author declares that there was no other use of
AI for this work.

\section{Bounds for the coefficients of $f_{P}(z)$}
\label{sec:coefficient-bounds}

\begin{lemma}
\label{lem:blaschke}
Let $P \in \bbZ[z]$ be irreducible and non-reciprocal, of degree $d \geq 1$,
with $P(0) \neq 0$ and $M(P) \leq 1.3957$. There exist functions $F$ and $G$,
holomorphic in a neighbourhood of the closed unit disk and with real Taylor
coefficients, such that $F(0) = G(0) = 1$, $f_{P} = F/G$ and
$|F(z)|, |G(z)| \leq M(P)$ for $|z| \leq 1$. Writing
$F(z) = \sum_{i \geq 0} F_{i} z^{i}$ and $G(z) = \sum_{i \geq 0} G_{i} z^{i}$,
we have
\begin{equation}
\label{eq:FG-bound}
\left| F_{i} \right|, \left| G_{i} \right| \leq M(P) - M(P)^{-1} \qquad (i \geq 1).
\end{equation}

The Taylor coefficients of $f_{P}(z) = 1 + \sum_{i \geq 1} a_{i} z^{i}$
are integers. If $j$ is the least positive integer for which $a_{j} \neq 0$,
then $\left| a_{j} \right| = 1$.
\end{lemma}

\begin{proof}
Let $p_{d}$ be the leading coefficient of $P$. Recall from \eqref{eq:f} that
\[
f_{P}(z) = \frac{p_{d}}{P(0)} \frac{P(z)}{z^{d} P(1/z)}.
\]
Since $\left| p_{d} \right|, |P(0)| \leq M(P) < 2$, both $p_{d}$ and $P(0)$ are
$\pm 1$. Replacing $P$ by $-P$ if necessary, we may suppose that $P$ is monic,
as this leaves $f_{P}$ unchanged. By irreducibility and non-reciprocity, $P(z)$
and $z^{d} P(1/z)$ are relatively prime. Thus $P$ has no root on the unit
circle, since the inverse of such a root would be its complex conjugate and
hence also a root of $P$.

In the factorisation of $P$, replace each factor $z - \alpha$ with $|\alpha|<1$
by $1 - \overline{\alpha} z$. The resulting polynomial, $E$, has real
coefficients, since the nonreal roots occur in conjugate pairs. Its constant
term has absolute value $\prod_{|\alpha| > 1} |\alpha| = M(P)$. Choose its sign
so that $E$ satisfies $E(0) = M(P)$. It has no zero
in the closed unit disk. Moreover, $|E(z)| = |P(z)|$ for $|z| = 1$, since
$\left| 1 - \overline{\alpha} z \right| = |z - \alpha|$ there. Put
\[
F(z) = M(P) \frac{P(0) P(z)}{E(z)}, \qquad
G(z) = M(P) \frac{z^{d} P(1/z)}{E(z)}.
\]
Both functions are holomorphic near the closed unit disk, with real Taylor
coefficients, and $F(0) = G(0) = 1$, $F/G = f_{P}$. Since $P$ is real, $F$ and
$G$ both have modulus $M(P)$ on the unit circle. The bounds
$|F(z)|, |G(z)| \leq M(P)$ for $|z| \leq 1$ stated in the lemma follow by the
maximum modulus principle.

For $H(z) = \sum_{n \geq 0} H_{n} z^{n}$ equal to $F$ or $G$, apply Cauchy's
formula to the coefficient of $z^{n}$ in $H(z)\left( 1 + xz^{n} \right)^{2}$,
where $n \geq 1$ and $x$ is real. For $|z|=1$, we have
$\left| 1+xz^{n} \right|^{2}=1+x^{2}+x \left( z^{n}+z^{-n} \right)$.
Combining this with $H_{0} = 1$, we obtain
\[
\left| H_{n} + 2x \right| \leq \frac{M(P)}{2\pi} \int_{-\pi}^{\pi}
\left| 1 + xe^{in\theta} \right|^{2}\,d\theta
= M(P) \left( 1 + x^{2} \right).
\]
Taking
$x = \pm M(P)^{-1}$ gives \eqref{eq:FG-bound}. In fact, this result goes back to
Wiener (see Bohr \cite{Bohr}).

Since $f_{P}(z) = P(0) P(z)/\left( z^{d} P(1/z) \right)$ and the denominator has
constant term $1$, the $a_{i}$ are integers. Infinitely many are nonzero, since
the denominator is nonconstant and relatively prime to the numerator. Comparing
coefficients in $F = f_{P} G$ gives
\begin{equation}
\label{eq:FG-coefficients}
F_{i} = G_{i} + \sum_{r = 1}^{i} a_{r} G_{i - r} \qquad (i \geq 0).
\end{equation}

Since $G_{0} = 1$, \eqref{eq:FG-coefficients} gives $a_{j} = F_{j} - G_{j}$.
Hence, by \eqref{eq:FG-bound},
\[
0 < \left| a_{j} \right| \leq 2\left( M(P) - M(P)^{-1} \right) < 1.36,
\]
so $\left| a_{j} \right| = 1$ by integrality.
\end{proof}

For the rest of this section let $P$, $F$ and $G$ be as in
Lemma~\ref{lem:blaschke}. We write $j < k < \ell < m$ for the first four
positive exponents with nonzero coefficients in $f_{P}$.

\begin{lemma}
\label{lem:twice-j-values}
If $\sum_{j < r < 2j} a_{r}^{2} \leq 2$, then $a_{2j} \in \{0, 1\}$.
\end{lemma}

\begin{proof}
Put $A = \sum_{j < r < 2j} a_{r} z^{r}$. To cancel the terms of degrees strictly
between $j$ and $2j$ in $p^{2} f_{P} - q^{2}$, take
$p = 4 + 3a_{j} z^{j} - A + 3z^{2j}$ and
$q = 4 + a_{j} z^{j} + A - 3z^{2j}$.
We chose the coefficients of $p$ and $q$ so that the argument below gives
$a_{2j} < 2$ (see \verb!Flammang_Lemma_2_2.gp!).

By Lemma~\ref{lem:blaschke}, $a_{j}^{2} = 1$. Since
$z^{j} A = O\left( z^{2j + 1} \right)$, we have
\begin{align*}
p^{2} - q^{2} &= 16a_{j} z^{j} - 16A + 56z^{2j} + O\left( z^{2j + 1} \right),\\
p^{2}\left( f_{P} - 1 \right) &= 16a_{j} z^{j} + 16A
+ \left( 16a_{2j} + 24 \right) z^{2j} + O\left( z^{2j + 1} \right).
\end{align*}
Adding and multiplying by $G$, we find that the coefficient of $z^{2j}$ in
$p^{2} F - q^{2} G$ is $16\left( a_{2j} + 2a_{j} G_{j} + 5 \right)$, since
$G_{0} = 1$. By Cauchy's integral formula and Parseval's identity, we obtain
\begin{align*}
16\left| a_{2j} + 2a_{j} G_{j} + 5 \right|
& \leq \frac{M(P)}{2\pi} \int_{-\pi}^{\pi}
\left( \left| p\left( e^{i\theta} \right) \right|^{2}
+ \left| q\left( e^{i\theta} \right) \right|^{2} \right)\,d\theta \\
& = M(P) \left( 60 + 2 \sum_{j < r < 2j} a_{r}^{2} \right).
\end{align*}

Hence
\begin{equation}
\label{eq:twice-j-bound}
a_{2j} + 2a_{j} G_{j} + 5 \leq \frac{M(P)}{8} \left( 30 + \sum_{j < r < 2j} a_{r}^{2} \right).
\end{equation}

By hypothesis, the sum on the right-hand side of \eqref{eq:twice-j-bound} is at
most $2$. Since $\left| G_{j} \right| < 0.68$ by \eqref{eq:FG-bound}, we obtain
\[
a_{2j} \leq 4M(P) - 5 - 2a_{j} G_{j} < 4M(P) - 5 + 1.36 \leq 1.9428 < 2.
\]

The reciprocal $z^{d} P(1/z)$ also satisfies the hypotheses of Lemma~\ref{lem:blaschke}
and has associated function $1/f_{P}$. Since
$\left( f_{P} - 1 \right)^{2} = z^{2j} + O\left( z^{2j + 1} \right)$ and
$3j \geq 2j + 1$, the geometric series gives
\begin{equation}
\label{eq:reciprocal-expansion}
\frac{1}{f_{P}(z)} = 1 - a_{j} z^{j} - \sum_{j < r < 2j} a_{r} z^{r}
+ \left( 1 - a_{2j} \right) z^{2j} + O\left( z^{2j + 1} \right).
\end{equation}
Thus the first positive exponent with nonzero coefficient is still $j$ and the
sum of squares in the statement of the lemma is unchanged. Applying the bound
just proved to the reciprocal gives $1 - a_{2j} < 2$. Hence $-1 < a_{2j} < 2$
and the assertion follows by integrality.
\end{proof}

\begin{lemma}
\label{lem:second-coefficient}
We have $\left| a_{k} \right| = 1$. If $k = 2j$, then $a_{k} = 1$ and
$1/f_{P}(z) = 1 - a_{j} z^{j} + O\left( z^{2j + 1} \right)$.
\end{lemma}

\begin{proof}
If $k = 2j$, then $\sum_{j < r < 2j} a_{r}^{2} = 0$. Since $a_{2j} \neq 0$,
Lemma~\ref{lem:twice-j-values} gives $a_{k} = a_{2j} = 1$. The asserted
expansion of $1/f_{P}$ follows from \eqref{eq:reciprocal-expansion}.

Suppose now that $k \neq 2j$. Since $F_{j} - G_{j} = a_{j}$, we have
$\left| G_{j} \right| \geq 1 - \left| F_{j} \right| > 0.32$. The positive
integers $j, k - j, k$ are distinct. Thus Parseval's identity applied to $G$
gives
\[
G_{k}^{2} + G_{k - j}^{2} \leq M(P)^{2} - 1 - G_{j}^{2}
< M(P)^{2} - 1 - 0.32^{2}.
\]
By \eqref{eq:FG-coefficients} and the Cauchy--Schwarz inequality,
\begin{align*}
\left| a_{k} \right| &= \left| F_{k} - G_{k} - a_{j} G_{k - j} \right|
\leq \left| F_{k} \right| + \sqrt{2\left( G_{k}^{2} + G_{k - j}^{2} \right)}\\
&< 0.68 + \sqrt{2\left( 1.3957^{2} - 1 - 0.32^{2} \right)} < 2.
\end{align*}
Hence $\left| a_{k} \right| = 1$ in either case.
\end{proof}

\begin{lemma}
\label{lem:third-coefficient}
If $\ell < \min\{3j, j + k\}$ and $\ell \neq 2j$, then
$\left| a_{\ell} \right| = 1$.
\end{lemma}

\begin{proof}
Suppose that $\ell < \min\{3j, j + k\}$ and $\ell \neq 2j$. Put
$s = \sgn\left( a_{\ell} \right)$. To make the coefficients of
$(4 - R) F$ and $(4 + R) G$ agree below degree $\ell$, take
\[
R = 2a_{j} z^{j} + 2a_{k} z^{k} - z^{2j} - 4sz^{\ell}.
\]
The last term contributes $8s$ to the coefficient of $z^{\ell}$ in the
difference. In $R\left( f_{P} - 1 \right)$ the terms of degree $j$ multiply to
give $2z^{2j}$. Every other product has degree at least
$\min\{j + k, 3j\} > \ell$. Thus, since $G_{0} = 1$,
\begin{align*}
(4 - R) F - (4 + R) G
&= G\left( 4\left( f_{P} - 1 \right) - 2R - R\left( f_{P} - 1 \right) \right)\\
&= \left( 4a_{\ell} + 8s \right) z^{\ell} + O\left( z^{\ell + 1} \right).
\end{align*}
If $\left| a_{\ell} \right| \geq 2$, then
$\left| 4a_{\ell} + 8s \right| \geq 16$, so in at least one of $(4 - R) F$ and
$(4 + R) G$ the coefficient of $z^{\ell}$ has absolute value at least $8$. Both
products have constant term $4$.

The sum of the squares of the coefficients of $4 \pm R$ is
$4^{2} + 2^{2} + 2^{2} + 1^{2} + 4^{2} = 41$ if $k \neq 2j$, since then
$j, k, 2j, \ell$ are distinct. If $k = 2j$, the coefficient of $z^{2j}$ in $R$
is $2a_{k} - 1 = 1$ by Lemma~\ref{lem:second-coefficient}, so the sum is $37$.
Applying Parseval's identity to a product whose coefficient of degree $\ell$ has
absolute value at least $8$, retaining just degrees $0$ and $\ell$ and using the
bounds for $F$ and $G$ on the unit circle, gives
$80 = 4^{2} + 8^{2} \leq 41M(P)^{2} \leq 41 \cdot 1.3957^{2} < 80$,
a contradiction. Thus $\left| a_{\ell} \right| = 1$.
\end{proof}

\section{Comparison of \texorpdfstring{$f_{P}$ and $f_{T_{P}}$}{f\_P and f\_(T\_P)}}
\label{sec:first}

Let $P$ satisfy the hypotheses of Proposition~\ref{prop:objective}.
We shall prove that, after replacing $P$ by its reciprocal if necessary,
$f_{P} = f_{T_{P}}$, where $T_{P}$ is the trinomial defined in \eqref{eq:T}.
In this section we show that the Taylor expansions of $f_{P}$ and $f_{T_{P}}$
agree up to, and including, the degree $j + k$ term.
In Section~\ref{sec:late} we rule out a first difference of higher degree.

We retain the notation of Section~\ref{sec:coefficient-bounds}, with $F$, $G$,
the coefficients $a_{i}$ and the indices $j$, $k$, $\ell$ and $m$ referring
to the current choice of $P$.
We show that we may assume that $k \neq 2j$ and that $a_{2j}$ is even, as this
will simplify our proofs.

By Lemma~\ref{lem:second-coefficient}, if $k = 2j$, then we can write
\[
f_{z^{d}P(1/z)}(z) = \frac{1}{f_{P}(z)} = 1 - a_{j}z^{j} + O\left( z^{2j + 1} \right).
\]
So the degree of the second term of positive degree with a nonzero coefficient
in the expansion of $f_{z^{d}P(1/z)}(z)$ is at least $2j + 1$. The degree of the
first such term remains $j$ and the coefficient of the degree $2j$ term is $0$.
So we may replace $P$ by its reciprocal if necessary to make $k \neq 2j$ and
$a_{2j}$ even.

If $k < 2j$, then expanding by the geometric series gives
\begin{align*}
\frac{1}{f_{P}(z)} - 1
& = -\left( f_{P}(z) - 1 \right) + \left( f_{P}(z) - 1 \right)^{2} + O\left( z^{3j} \right) \\
& = -\left( f_{P}(z) - 1 \right) + a_{j}^{2}z^{2j} + O\left( z^{j + k} \right).
\end{align*}

Since $a_{j}^{2} = 1$, replacing $P$ by its reciprocal leaves both $j$ and $k$
unchanged and replaces $a_{2j}$ by $1 - a_{2j}$. Thus in this case we replace $P$
by its reciprocal if and only if $a_{2j}$ is odd.

Of course, if $k > 2j$, then $f_{P}(z)$ already has the desired properties that
$k \neq 2j$ and $a_{2j} = 0$ is even.

In Sections~\ref{sec:first} and \ref{sec:late}, $P$ denotes the polynomial chosen
in this way.

From \eqref{eq:T} and $\left| a_{j} \right|=\left| a_{k} \right|=1$, we obtain
\begin{align}
\label{eq:trinquot}
f_{T_{P}}(z) & = \frac{1 + a_{j}z^{j} - a_{j}a_{k}z^{j + k}}{1 - a_{k}z^{k} - a_{j}a_{k}z^{j + k}}
= 1+ \frac{a_{j}z^{j}+a_{k}z^{k}}{1 - a_{k}z^{k} - a_{j}a_{k}z^{j + k}} \nonumber\\
& = 1 + a_{j}z^{j} + a_{k}z^{k} + a_{j}a_{k}z^{j + k} + O\left( z^{j + k + 1} \right),
\end{align}
since $1/ \left( 1 - a_{k}z^{k} - a_{j}a_{k}z^{j + k} \right)=1+a_{k}z^{k}
+O\left( z^{j + k} \right)$.

If $f_{P} \neq f_{T_{P}}$, write their difference as
\begin{equation}
\label{eq:first-difference}
f_{P} - f_{T_{P}} = Dz^{N} + O\left( z^{N + 1} \right),
\end{equation}
where $N>k$ and $D$ is a nonzero integer.

We first exclude $N \leq j+k$.

\subsection{A coefficient estimate and reduction to two cases}

We use the following estimate in this section and in Section~\ref{sec:late} to
obtain lower bounds for $M(P)$.

\begin{lemma}
\label{lem:coefficient-estimate}
Let $P$ satisfy the hypotheses of Lemma~\ref{lem:blaschke} and let $p$ and $q$
be polynomials. If
\[
p(z)f_{P}(z)-q(z)=Cz^{n}+O\left( z^{n+1} \right)
\]
for some integer $n \geq 0$, then
\begin{equation}
\label{eq:circle}
\left| C \right| \leq \frac{M(P)}{2\pi}\int_{-\pi}^{\pi}
\left( \left| p\left( e^{i\theta} \right) \right|
+ \left| q\left( e^{i\theta} \right) \right| \right)\,d\theta.
\end{equation}
\end{lemma}

\begin{proof}
Since $pF-qG=G \left( pf_{P}-q \right)$ and $G(0)=1$, $C$ is also the coefficient
of $z^{n}$ in $pF-qG$. By Cauchy's integral formula for Taylor coefficients,
\[
C=\frac{1}{2\pi}\int_{-\pi}^{\pi}
\left( p \left( e^{i\theta} \right) F \left( e^{i\theta} \right)
-q \left( e^{i\theta} \right) G \left( e^{i\theta} \right) \right)
e^{-in\theta}\,d\theta.
\]

Since $|F(z)|, |G(z)| \leq M(P)$ on the unit circle by Lemma~\ref{lem:blaschke},
\eqref{eq:circle} follows.
\end{proof}

We now use Lemma~\ref{lem:coefficient-estimate} to reduce the study of first
differences of degree at most $j+k$ to two cases.

\begin{lemma}
\label{lem:early-reduction}
Let $P$ be chosen as at the beginning of Section~\ref{sec:first}.
If \eqref{eq:first-difference} holds with $N \leq j+k$, then
$N=\ell<j+k$, $a_{\ell}=a_{j}$ and, for some positive integer $g$,
one of the following holds.
\begin{enumerate}
\item[\textup{(a)}] $\left( j,k,\ell \right)=\left( 3g,4g,5g \right)$,
$m>2j$ and $a_{k}=-1$.
\item[\textup{(b)}] $\left( j,k,\ell \right)=\left( 3g,5g,7g \right)$
and $a_{j}=-a_{k}$.
\end{enumerate}
\end{lemma}

\begin{proof}
We first use Lemma~\ref{lem:coefficient-estimate} to exclude the eight cases in
Table~\ref{tab:early}. Rows 7 and 8 will then rule out $N=j+k$, while rows 1--6
will enable us to reduce the case $N<j+k$ to (a) and (b).

For each row, let $n$ and $c$ be as in Table~\ref{tab:early}.
The degree $n$ at which we apply Lemma~\ref{lem:coefficient-estimate}
may exceed the degree $N$ of the first difference in \eqref{eq:first-difference}.
For example, in row~2 we have $N=\ell$ but $n=m$.

Since the
conditions in the row need not determine $a_{n}$, we use $c$ in its place
and seek polynomials $p,q \in \bbZ[z]$ such that
\begin{equation}
\label{eq:finite-coefficient}
p(z)\left( 1 + \sum_{i = 1}^{n - 1}a_{i}z^{i} + cz^{n} \right) - q(z)
= C_{0}z^{n} + O\left( z^{n + 1} \right),
\end{equation}
where $C_{0} \neq 0$. Replacing $c$ by $a_{n}$ leaves the coefficients of
degree less than $n$ unchanged, so Lemma~\ref{lem:coefficient-estimate}
applies with $C=C_{0}+\left( a_{n}-c \right)p(0)$.
Thus if $C_{0}\left( a_{n} - c \right)p(0) \geq 0$, then $|C| \geq \left| C_{0} \right|$.
In this case, if
\begin{equation}
\label{eq:LHS1}
\frac{1}{2\pi|C_{0}|}\int_{-\pi}^{\pi}
\left( \left| p\left( e^{i\theta} \right) \right|
+ \left| q\left( e^{i\theta} \right) \right| \right)\,d\theta
< \frac{1}{1.3957}=0.7164\ldots,
\end{equation}
then \eqref{eq:circle} gives $\left| C_{0} \right| \leq |C| < M(P) \left| C_{0} \right|/1.3957$,
contrary to $M(P)<\mu<1.3957$.

\begin{table}[htbp]
\caption{Upper bounds for the left-hand side of \eqref{eq:LHS1}.}
\label{tab:early}
\centering\small
\setlength{\tabcolsep}{3pt}
\begin{tabular}{cllp{0.35\textwidth}lr}
\toprule
Row & $n$ & $c$ & Conditions & Monomials & Bound\\
\midrule
1   & $\ell$ &    $a_{\ell}$                 & $k < \ell < 2j$ and either\newline $\ell \neq 2k - j$ or $a_{\ell} \neq a_{j}$        & $a_{j}a_{k}z^{k-j}, a_{k}cz^{\ell-k}, cz^{2j-\ell}$
& $0.716000$\\ \addlinespace
2   &    $m$ &    $\sgn\left( a_{m} \right)$ & $\ell = 2k - j$, $a_{\ell} = a_{j}$\newline and $m < 2j$                       & $a_{j}a_{k}z^{k-j}, a_{j}cz^{m-2k+j}, cz^{2j-m}$
& $0.715594$\\ \addlinespace
3   & $\ell$ & $\sgn\left( a_{\ell} \right)$ & $2j < k < \ell < j + k$ & $a_{k}cz^{\ell-k}, a_{j}a_{k}cz^{j+k-\ell}, a_{k}z^{k-2j}$
& $0.716399$\\ \addlinespace
4   & $\ell$ &          $a_{\ell}$           & $k<2j<\ell<j+k$ and\newline either $\ell \neq 2k-j$ or $a_{\ell} \neq a_{j}$ & $cz^{\ell-2j}, a_{j}a_{k}cz^{j+k-\ell}, a_{k}z^{2j-k}$
& $0.714518$\\ \addlinespace
5   & $\ell$ &          $a_{j}$              & $k < 2j < \ell = 2k - j < j + k$,\newline $a_{\ell} = a_{j}$, and either\newline $3k \neq 5j$ or $a_{j} \neq -a_{k}$ & $a_{k}z^{2j-k}, a_{j}z^{2k-3j}$
& $0.715593$\\ \addlinespace
6   &  $2j$  &            $1$                & $\ell = 2k - j < 2j \leq m$,\newline $a_{\ell} = a_{j}$, $a_{2j} \geq 1$, and\newline either $3k \neq 4j$ or $a_{k} \neq 1$ & $a_{j}a_{k}z^{k-j}, a_{j}z^{3j-2k}$
& $0.715330$\\ \addlinespace
7   &  $j+k$ &           $0$                 & $k \neq 2j$, $\ell \geq j + k$ and\newline $a_{j}a_{k}a_{j + k} \leq 0$ & $a_{j}z^{j}, a_{j}a_{k}z^{k-j}$
& $0.716150$\\ \addlinespace
8   &  $j+k$ &          $2a_{j}a_{k}$        & $k \neq 2j$, $\ell \geq j + k$ and\newline $a_{j}a_{k}a_{j + k} \geq 2$ & $a_{j}z^{j}, a_{j}a_{k}z^{k-j}$
& $0.703112$\\ \bottomrule
\end{tabular}
\end{table}

By Lemmas~\ref{lem:blaschke} and \ref{lem:second-coefficient},
$\left| a_{j} \right|=\left| a_{k} \right|=1$.
In rows 1, 4 and 5, we have $\ell<j+k<3j$ and $\ell \neq 2j$, so
$\left| a_{\ell} \right|=1$ by Lemma~\ref{lem:third-coefficient}.

For each row, we express the polynomial multiplied by $p$ in \eqref{eq:finite-coefficient}
in terms of the monomials in $z$ given in the Monomials column in Table~\ref{tab:early}.
Treating these monomials as independent variables,
we construct four positive definite symmetric integer matrices $A_{1},\ldots,A_{4}$
and put $p=\bv^{T} \left( A_{1}-A_{2} \right)\bv$
and $q=\bv^{T} \left( A_{3}-A_{4} \right)\bv$,
where $\bv$ is a column vector of monomials in these variables.

Write $cz^{n}$ (or $a_{j}a_{k}z^{n}$ in rows 7 and 8, where $|c| \neq 1$)
as a monomial in these
independent variables. We choose the matrices so that the left-hand side of
\eqref{eq:finite-coefficient} is this monomial times a polynomial with positive
constant term. This gives \eqref{eq:finite-coefficient} since each variable has
positive degree in $z$.

Take the entries of $\bv$ to be all monomial divisors of this monomial.
E.g., in row 7, with $X=a_{j}z^{j}$ and $Y=a_{j}a_{k}z^{k-j}$, we have
$a_{j}a_{k}z^{j+k}=X^{2}Y$ and take $\bv=\left(1,Y,X,XY,X^{2},X^{2}Y\right)^{T}$.

For each row, put $A=A_{1}+A_{2}+A_{3}+A_{4}$. As we show below, this construction
gives $\tr(A)/\left| C_{0} \right|$ as an upper bound for the left-hand side of
\eqref{eq:LHS1}. Starting with four zero matrices,
we use the Douglas--Rachford algorithm, an iterative method for finding a point
common to two convex sets. Here the points are quadruples of real symmetric matrices.
The first convex set is defined by linear equations arising from
\eqref{eq:finite-coefficient}, the cancellation of certain off-diagonal
terms in $\overline{\bv}^{T}A\bv$ and a prescribed value of $\tr(A)$.
The second convex set consists of quadruples of positive semidefinite matrices.
We project onto the first set by least squares and onto the second by
replacing the negative eigenvalues of each matrix by zero.

Finally, we scale and round the entries to integers, correct the coefficient
identities exactly and add a small multiple of the identity matrix to each matrix
to ensure positive definiteness. Since each entry of $\bv$ has absolute value $1$ for $|z| = 1$,
the diagonal terms in $\overline{\bv}^{T} A \bv$ sum to $\tr\left( A \right)$.

On the unit circle, each off-diagonal term is a constant multiple of a quotient
of two entries of $\bv$. If the two entries have different degrees in $z$, their
quotient is $\pm z^{r}$ for some nonzero integer $r$, and
\[
\frac{1}{2\pi}\int_{-\pi}^{\pi}e^{ir\theta}\,d\theta=0.
\]
For each row of Table~\ref{tab:early}, we check by exact
arithmetic that the constant term of the off-diagonal sum is nonpositive and
vanishes unless $\ell=2k-j$ in rows 1 and 4, $3k=5j$ in row 5 or $3k=4j$ in row 6.
Hence
\[
\frac{1}{2\pi} \int_{-\pi}^{\pi}
\overline{\bv\left( e^{i\theta} \right)}^{T} A \bv\left( e^{i\theta} \right)\,d\theta
\leq \tr\left( A \right).
\]
Write each $\bv^{T}A_{i}\bv$ as a sum of squares of linear forms with real
coefficients. Since $\left| L(\bv)^{2} \right| = L\left( \overline{\bv} \right)L(\bv)$
for each such form $L$, the triangle inequality gives $|p|+|q| \leq \overline{\bv}^{T}A\bv$.
Hence the left-hand side of \eqref{eq:LHS1} is at most $\tr(A)/\left| C_{0} \right|$.

The PARI/GP program \verb!Flammang_Table1_generate.gp! uses a numerical
search to find the matrices and exact arithmetic to verify positive
definiteness, the coefficient identities and the upper bounds in
Table~\ref{tab:early}. Run \verb!check_all_rows()! for all eight rows
or, for example, \verb!do_row7_work()! for row 7.

For each row of Table~\ref{tab:early}, it remains to check that
$C_{0}\left( a_{n}-c \right)p(0) \geq 0$ under the stated conditions.
In rows 1, 4 and 5, we have $a_{n}=c$. In rows 2, 3, 6 and 8, the construction
gives $\sgn \left( C_{0} \right)=\sgn(c)$ and $p(0) \geq 0$, while the conditions
in the table give $\sgn \left( a_{n} \right) = \sgn(c)$ and $\left| a_{n} \right|
\geq |c|$. In row 7, we have $c=0$, $\sgn \left( C_{0} \right) =a_{j}a_{k}$ and
$p(0) \leq 0$, while $a_{j}a_{k}a_{j+k}\leq 0$. Thus $|C| \geq \left| C_{0} \right|$
in every row. Since all the upper bounds in Table~\ref{tab:early} are less than
$1/1.3957$, each row yields the contradiction following \eqref{eq:LHS1}.

It remains to show that these exclusions leave only the two possibilities
stated in the lemma.

If $N=j+k$, then \eqref{eq:trinquot} and \eqref{eq:first-difference} give
$\ell \geq j+k$ and $a_{j+k} \neq a_{j}a_{k}$. Since $k \neq 2j$,
the exclusion of rows 7 and 8 of Table~\ref{tab:early} gives
$0<a_{j}a_{k}a_{j+k}<2$, so $a_{j+k}=a_{j}a_{k}$, a contradiction.
Thus $N<j+k$ and hence $N=\ell$ by \eqref{eq:trinquot}.

Row 3 of Table~\ref{tab:early} rules out $k>2j$, so $k<2j$ by our
choice of $P$. If $\ell=2j$, then $\sum_{j<r<2j}a_{r}^{2}=a_{k}^{2}=1$.
Since $a_{2j}$ is even, Lemma~\ref{lem:twice-j-values} gives $a_{2j}=0$,
contrary to $a_{\ell} \neq 0$. Thus $\ell \neq 2j$.
If $\ell<2j$, row 1 forces $\ell=2k-j$ and $a_{\ell}=a_{j}$.
If $\ell>2j$, row 4 gives the same conclusion.

Suppose first that $\ell<2j$. Row 2 of Table~\ref{tab:early} forces $m \geq 2j$.
Thus $\sum_{j<r<2j}a_{r}^{2}=a_{k}^{2}+a_{\ell}^{2}=2$, so Lemma~\ref{lem:twice-j-values}
and the evenness of $a_{2j}$ give $a_{2j}=0$ and hence $m>2j$.
In passing from $f_{P}$ to $1/f_{P}$, the coefficients of positive
degree less than $2j$ change sign and the coefficient of $z^{2j}$ becomes
$1$. Since the exclusion of row 6 did not use the evenness of $a_{2j}$,
we may apply it to the reciprocal of $P$, obtaining $3k=4j$ and
$-a_{k}=1$. Hence $\left( j,k,\ell \right)=\left( 3g,4g,5g \right)$
for some positive integer $g$, giving (a).

If $\ell>2j$, row 5 of Table~\ref{tab:early} forces $3k=5j$ and
$a_{j}=-a_{k}$. Since $\ell=2k-j$, this gives (b).
\end{proof}

\subsection{Agreement through degree $j+k$}

Let $F$ and $G$, including their power series, be as in Lemma~\ref{lem:blaschke},
so that $f_{P}=F/G$, $F(0)=G(0)=1$ and $|F(z)|, |G(z)| \leq M(P)$ for $|z| \leq 1$.

For a finite set $I$ of nonnegative integers, put
\[
F_{I} = \left( F_{r - s} \right)_{r,s \in I}
\qquad \text{and} \qquad
G_{I} = \left( G_{r - s} \right)_{r,s \in I},
\]
where $F_{i} = G_{i} = 0$ for $i < 0$. The rows and columns are indexed by the
elements of $I$ in increasing order.

\begin{lemma}
\label{lem:early-first}
If \eqref{eq:first-difference} holds with $N < j + k$, then the first three
nonzero terms of positive degree in $f_{P}$ are
$-\eta z^{3g}, \eta z^{5g}, -\eta z^{7g}$, with $g \geq 1$ and
$\eta \in \{-1, 1\}$.
\end{lemma}

\begin{proof}
By Lemma~\ref{lem:early-reduction}, it suffices to exclude case~\textup{(a)}.
Suppose that this case holds. Since $m > 2j = 6g$, we have
$f_{P}(z) = 1 + a_{j}z^{3g} - z^{4g} + a_{j}z^{5g} + O\left( z^{6g + 1} \right)$.

For each choice of $a_{j}=\pm 1$, we seek polynomial multiples of $F$ and $G$ for
which Parseval's identity gives $M(P)>1.3957$. Let $I = \left\{ 0, g, 2g, 3g, 4g, 5g \right\}$
and $\bI = \left( 1, z^{g}, z^{2g}, z^{3g}, z^{4g}, z^{5g} \right)$. Let $\bp$
and $\bq$ be real column vectors of length $6$, not both zero.

Applying Parseval's identity to the products $\left( \bI \bp \right)F$ and
$\left( \bI \bq \right)G$ and retaining only the terms of degrees in $I$ gives
\begin{equation}
\label{eq:3.3a}
\frac{\left\| F_{I}\bp \right\|^{2} + \left\| G_{I}\bq \right\|^{2}}
{\left\| \bp \right\|^{2} + \left\| \bq \right\|^{2}}
\leq M(P)^{2}<1.3957^{2},
\end{equation}
by our hypothesis about $M(P)$.

Since $f_{P}$ contains only powers of $z^{g}$ up to, and including, the degree
$5g$ term, \eqref{eq:FG-coefficients} shows that the numerator of the left-hand
side of \eqref{eq:3.3a} is a quadratic form in $G_{0},G_{g},\ldots,G_{5g}$. Since
we seek a lower bound, we may treat $G_{g}, \ldots, G_{5g}$ as independent real
variables. For fixed $\bp$ and $\bq$, we determine the minimum of the left-hand
side of \eqref{eq:3.3a} subject to $G_{0}=1$ by completing the square. We then vary
the components of $\bp$ and $\bq$ one at a time in successively smaller steps,
retaining only changes that increase this minimum. By rescaling and rounding,
we find integer vectors for which this minimum exceeds $1.3957^{2}$.
In this way, we obtain
\[
\bp=\left( 5, -2a_{j}, 5, 3a_{j}, 0, 3a_{j} \right)^{T}
\quad \text{ and } \quad
\bq=\left( 9, 0, -3, -4a_{j}, 1, -2a_{j} \right)^{T}.
\]

For any two real row vectors $\bv$ and $\bw$ of length $6$, not both zero, the
Cauchy--Schwarz inequality gives
\begin{equation}
\label{eq:lem33-cs}
\left\| F_{I}\bp \right\|^{2} + \left\| G_{I}\bq \right\|^{2}
\geq \frac{\left( \bv F_{I}\bp + \bw G_{I}\bq \right)^{2}}
{\left\| \bv \right\|^{2} + \left\| \bw \right\|^{2}}.
\end{equation}

For our chosen $\bp$ and $\bq$, we proceed as follows to find $\bv$ and $\bw$
for which the right-hand side of \eqref{eq:lem33-cs} is independent of $G_{g},\ldots,G_{5g}$
and hence gives a lower bound for the minimum of the left-hand side.

We first determine the values of $G_{g}, \ldots,G_{5g}$ at which the numerator of the left-hand side of \eqref{eq:3.3a} attains
its minimum, subject to $G_{0}=1$. These values satisfy
\begin{align*}
& 5318212066 \left( G_{g}, G_{2g}, G_{3g}, G_{4g}, G_{5g} \right) \\
= & 
\left( 1665307726a_{j},
-959560211,
-2606203978a_{j},
1593716594,
-2313934793a_{j}
\right).
\end{align*}

We initially take $\bv$ and $\bw$ to be the
transposes of $F_{I}\bp$ and $G_{I}\bq$, respectively, evaluated at these values.
This choice ensures that equality holds in \eqref{eq:lem33-cs} at the minimum.
Moreover, the coefficients of $G_{g}, \ldots, G_{5g}$ in $\bv F_{I}\bp + \bw G_{I}\bq$
all vanish, since they are half the corresponding partial derivatives of the
numerator evaluated at the minimum. We multiply both vectors by $8.7$, round
their entries to integers and adjust the resulting entries so that these five
coefficients still vanish and the resulting lower bound contradicts \eqref{eq:3.3a}.
In this way, we obtain
\begin{align*}
\bv & = \left( 44, 0, 30, 63a_{j}, -27, 54a_{j} \right),\\
\bw & = \left( 78, 26a_{j}, -40, -81a_{j}, 27, -30a_{j} \right).
\end{align*}
Using \eqref{eq:FG-coefficients}
with $G_{0} = 1$ and $a_{j}^{2} = 1$ gives
\begin{align*}
\bv F_{I}\bp
& = 1873 - 339a_{j}G_{g} + 321G_{2g} + 639a_{j}G_{3g} - 243G_{4g} + 270a_{j}G_{5g}, \\
\bw G_{I}\bq
& = 1233 + 339a_{j}G_{g} - 321G_{2g} - 639a_{j}G_{3g} + 243G_{4g} - 270a_{j}G_{5g}.
\end{align*}

Thus $\bv F_{I}\bp + \bw G_{I}\bq = 3106$ always holds. Since
$\left\| \bv \right\|^{2} + \left\| \bw \right\|^{2} = 27000$ and
$\|\bp\|^{2}+\|\bq\|^{2}=183$, it follows from \eqref{eq:3.3a} and \eqref{eq:lem33-cs}
that
\[
M(P)^{2} \geq \frac{3106^{2}}{27000 \cdot 183} > \frac{357}{183}>1.3957^{2},
\]
a contradiction.

The PARI/GP file \verb!Flammang_Lemma_3_3.gp! contains the code to
generate $\bp,\bq,\bv$ and $\bw$, including the calculation of the minimising values
of $G_{g},\ldots,G_{5g}$. To do so, call \verb!do_lemma_3_3_vector_work(a_j)! for
$a_{j}=\pm 1$.

To check that the above tuple of $G_{i}$'s gives the minimum, one can call
\verb!check_lemma_3_3_minimum(G, a_j)! with $5318212066\bG$
equal to
\[
[1665307726a_{j},-959560211,-2606203978a_{j},1593716594,-2313934793a_{j}].
\]
$\bp$ and $\bq$ can also be passed in as optional arguments. The
function checks that $\bG$ satisfies the five linear equations obtained by setting
the partial derivatives of the numerator of the left-hand side of \eqref{eq:3.3a}
with respect to $G_{g},\ldots,G_{5g}$ equal to zero. This suffices since the numerator
of the left-hand side of \eqref{eq:3.3a} is a sum of squares of affine functions
of these variables and is therefore convex.
\end{proof}

Since these initial terms also occur in $f_{P_{0}} \left( \eta z^{g} \right)$,
we now show that they determine the entire Taylor expansion.

\begin{lemma}
\label{lem:degree7}
If the first three nonzero terms of positive degree in $f_{P}$ are
$-\eta z^{3g}, \eta z^{5g}, -\eta z^{7g}$, with $g \geq 1$ and
$\eta \in \{-1, 1\}$, and $M(P) \leq 1.3957$, then
$f_{P}(z) = f_{P_{0}}\left( \eta z^{g} \right)$.
\end{lemma}

\begin{proof}
From the definition of $P_{0}$ in Section~\ref{sec:intro} and \eqref{eq:f}, we obtain
\begin{align*}
f_{P_{0}}(z) & = \frac{1 + z + z^{2} - z^{4} - z^{5} - z^{6} - z^{7}}
{1 + z + z^{2} + z^{3} - z^{5} - z^{6} - z^{7}}\\
& = 1 - z^{3} + z^{5} - z^{7} + O\left( z^{8} \right).
\end{align*}
Also $1/f_{P_{0}}(z) = 1 + z^{3} - z^{5} + z^{6} + O\left( z^{7} \right)$.

Let $I = \left\{ 0, g, \ldots, 7g \right\}$ and
$\bI = \left( 1, z^{g}, \ldots, z^{7g} \right)$. Putting
\begin{align*}
\bv_{F} & = \left( 1, \eta, 1, \eta, 0, -\eta, -1, -\eta \right)^{T},\\
\bv_{G} & = \left( 1, \eta, 1, 0, -1, -\eta, -1, -\eta \right)^{T},
\end{align*}
we have $f_{P_{0}}\left( \eta z^{g} \right) = \left( \bI \bv_{G} \right)/
\left( \bI \bv_{F} \right)$.

Suppose that the first nonzero term of
$f_{P}(z) - f_{P_{0}}\left( \eta z^{g} \right)$ has degree $n > 7g$.
Multiplication by $\left( \bI \bv_{F} \right)G(z)$ preserves this term,
since the multiplier has constant term $1$.
Hence $F_{I}\bv_{F} = G_{I}\bv_{G}$.
The coefficients of degree $n$ in $\left( \bI \bv_{F} \right)F(z)$ and
$\left( \bI \bv_{G} \right)G(z)$ differ by a nonzero integer, so the sum
of their squares is at least half the square of their difference and
hence at least $1/2$. Since
$\left\| \bv_{F} \right\|^{2} = \left\| \bv_{G} \right\|^{2} = 7$,
applying Lemma~\ref{lem:blaschke} and Parseval's identity to the two
products and retaining only the terms of degrees in $I \cup \left\{ n \right\}$, we obtain
\begin{equation}
\label{eq:pzero}
\left\| G_{I}\bv_{G} \right\|^{2} \leq 7M(P)^{2} - 1/4.
\end{equation}

For real vectors $\bp$ and $\bq$ of length $8$, not both zero,
the first inequality in \eqref{eq:3.3a} holds with our present choice of
$I$. Clearing the denominator and adding $9$ times \eqref{eq:pzero} gives
\[
\left\| F_{I}\bp \right\|^{2} + \left\| G_{I}\bq \right\|^{2}
+ 9\left\| G_{I}\bv_{G} \right\|^{2}
\leq \left( \left\| \bp \right\|^{2} + \left\| \bq \right\|^{2}
+ 63 \right)M(P)^{2} - 9/4.
\]

The multiplier $9$, obtained in our search for $\bp$ and $\bq$, controls the
influence of \eqref{eq:pzero} in that search. For fixed $\bp$ and $\bq$, we
minimise the left-hand side subject
to $G_{0}=1$ by completing the square in $G_{g}, \ldots, G_{7g}$. As in the proof
of Lemma~\ref{lem:early-first}, we vary the components of $\bp$ and $\bq$ to
increase the resulting lower bound for $M(P)^{2}$. In this way, we obtain
\[
\bp = \left( 2, 3\eta, -4, -4\eta, 6, -\eta, 5, -5\eta \right)^{T}
\text{ and }
\bq = \left( 5, 3\eta, -3, 2\eta, 4, -\eta, 2, 4\eta \right)^{T}.
\]

Adding $9$ times \eqref{eq:pzero} introduces a third squared norm,
that of $3G_{I}\bv_{G}$. We therefore use three row vectors $\bu$,
$\bv$ and $\bw$ in the analogue of \eqref{eq:lem33-cs}.

Proceeding as in the proof of Lemma~\ref{lem:early-first}, but with three vectors
and multiplying by $16$ instead of $8.7$ before rounding and adjusting the entries,
we obtain
\begin{align*}
\bu & = \left( 32, 50\eta, -52, -70\eta, 38, 0, 167, -163\eta \right),\\
\bv & = \left( 80, 52\eta, -22, 82\eta, 52, -62\eta, 67, 118\eta \right),\\
\bw & = \left( 48, 51\eta, 63, 40\eta, -23, -52\eta, -90, -88\eta \right).
\end{align*}
Using \eqref{eq:FG-coefficients} with $G_{0}=1$ and $\eta^{2}=1$ gives
$\bu F_{I}\bp + \bv G_{I}\bq + 3\bw G_{I}\bv_{G} = 8638$
for every choice of $G_{g}, \ldots, G_{7g}$.

Since $\left\| \bu \right\|^{2} + \left\| \bv \right\|^{2}
+ \left\| \bw \right\|^{2} = 137854$ and
$\left\| \bp \right\|^{2} + \left\| \bq \right\|^{2} = 216$,
the Cauchy--Schwarz inequality and our upper bound give
\[
\frac{2165}{4} < \frac{8638^{2}}{137854}
\leq \left\| F_{I}\bp \right\|^{2} + \left\| G_{I}\bq \right\|^{2}
+ 9\left\| G_{I}\bv_{G} \right\|^{2}
\leq 279M(P)^{2} - \frac{9}{4}.
\]
Thus $M(P)^{2} > 1087/558 > 1.3957^{2}$, a contradiction.

The PARI/GP file \verb!Flammang_Lemma_3_4.gp! contains
the code to generate $\bp$, $\bq$, $\bu$, $\bv$ and $\bw$, including
the calculation of the minimising values of $G_{g}, \ldots, G_{7g}$.
We call \verb!do_lemma_3_4_vector_work(e)! for $e=\eta=\pm 1$.
\end{proof}

\begin{lemma}
\label{lem:compare-early}
With $P$ chosen as at the start of this section, \eqref{eq:first-difference} implies $N>j+k$.
\end{lemma}

\begin{proof}
Suppose that \eqref{eq:first-difference} holds with $N \leq j + k$. By
Lemma~\ref{lem:early-reduction}, we have $N<j+k$. Since $M(P)<\mu<1.3957$,
Lemmas~\ref{lem:early-first} and \ref{lem:degree7} give
$f_{P}(z) = f_{P_{0}}\left( \eta z^{g} \right)$. Since $P_{0}$ is irreducible
and non-reciprocal, the numerator and denominator of $f_{P_{0}}$, normalised
to have constant term $1$, are relatively prime. By B\'ezout's identity,
they remain relatively prime after the substitution $z \mapsto \eta z^{g}$.
The fraction on the left is reduced since $P$ is irreducible and
non-reciprocal. Equality of the normalised numerators gives
$P(z) = \pm P_{0}\left( \eta z^{g} \right)$, so $M(P) = \mu$, a contradiction.
\end{proof}

\section{Equality of \texorpdfstring{$f_{P}$ and $f_{T_{P}}$}{f\_P and f\_(T\_P)}}
\label{sec:late}

\begin{lemma}
\label{lem:compare-late}
Under the hypotheses of Proposition~\ref{prop:objective} and the choice
of $P$ in Section~\ref{sec:first}, \eqref{eq:first-difference} cannot
hold with $N > j + k$.
\end{lemma}

\begin{proof}
Suppose that $f_{P} \neq f_{T_{P}}$. Recall from \eqref{eq:first-difference}
that $Dz^{N}$ is the first nonzero term of $f_{P} - f_{T_{P}}$.
By Lemma~\ref{lem:compare-early}, $N > j + k$.

We seek polynomials $p, q \in \bbZ[z]$ such that
\begin{equation}
\label{eq:late-pair}
p(z)\left( f_{T_{P}}(z) + \sgn\left( D \right)z^{N} \right) - q(z)
= C_{0}z^{N} + O\left( z^{N + 1} \right),
\end{equation}
with $p(0) > 0$ and $\sgn\left( D \right)C_{0} > 0$.
By \eqref{eq:first-difference} and \eqref{eq:late-pair},
Lemma~\ref{lem:coefficient-estimate} applies with $n = N$ and
$C = C_{0} + \left( D - \sgn\left( D \right) \right)p(0)$.
Since $D$ is a nonzero integer, the sign conditions above give
$|C| \geq \left| C_{0} \right|$.

Put
\[
X = a_{j}z^{j}, \qquad Y = a_{j}a_{k}z^{k-j}, \qquad
Z = a_{j}a_{k}\sgn\left( D \right)z^{N-j-k}.
\]
Since $X^{2}YZ = \sgn(D)z^{N}$ and the denominator of the
first fraction in \eqref{eq:trinquot} has constant term $1$, multiplying
\eqref{eq:late-pair} by this denominator gives the equivalent condition
\[
p\left( 1 + X - X^{2}Y + X^{2}YZ \right)
- q\left( 1 - XY - X^{2}Y \right)
= C_{0}z^{N} + O\left( z^{N + 1} \right).
\]

Since $j < k$ and $k \neq 2j$, either $j<k<2j$ or $k>2j$. In the latter case,
we distinguish whether $\deg(Y/X) = k-2j$ exceeds $\deg X = j$. This gives the
three cases in Table~\ref{tab:equal}.

\begin{table}[htbp]
\caption{The three cases for the construction of $p$ and $q$.}
\label{tab:equal}
\centering\small
\begin{tabular}{clll}
\toprule
Row & Condition & Monomials & Factors for $\bv$\\
\midrule
1 & $j < k < 2j$     & $Y, X/Y, Z$       & $Y, X/Y, XY, Z$    \\ \addlinespace
2 & $2j < k \leq 3j$ & $Y/X, X^{2}/Y, Z$ & $X, Y/X, X^{2}, Z$ \\ \addlinespace
3 & $k > 3j$         & $X, Y/X^{2}, Z$   & $X, Y/X, X^{2}, Z$ \\
\bottomrule
\end{tabular}
\end{table}

In each row, we treat the three monomials in the third column as
independent variables. All three have positive degree in $z$, except
that $X^{2}/Y = a_{j}a_{k}$ in row~2 when $k = 3j$.

For each row of Table~\ref{tab:equal}, let $\bv$ be the column vector
whose $16$ entries are the products over all subsets of the four factors
in the last column, including the empty product $1$. We order these
monomials lexicographically by their exponent triples in the three
independent variables, taken in the order given in the third column.
In each row, the four factors have product $X^{2}YZ$ and, as in the
construction for Table~\ref{tab:early}, $\bv$ includes all monomial
divisors of this monomial in $X,Y,Z$.

As in the proof of Lemma~\ref{lem:early-reduction}, we construct four
positive definite symmetric integer matrices $A_{1}, \ldots, A_{4}$
of order $16$ and hence $p$, $q$ and $A$.

In each row, we choose the matrices so that $p(0) > 0$ and
\[
p\left( 1 + X - X^{2}Y + X^{2}YZ \right)
- q\left( 1 - XY - X^{2}Y \right) = X^{2}YZR,
\]
where $R$ is a polynomial in the three independent variables with
positive constant term. In row~2, we also require that every nonconstant
monomial of $R$ be divisible by $Y/X$ or $Z$. Thus, even when $k = 3j$,
every nonconstant monomial of $R$ has positive degree in $z$ after
substitution.

Since $X^{2}YZ = \sgn(D)z^{N}$, this gives \eqref{eq:late-pair} with
$\sgn(D)C_{0}$ equal to the constant term of $R$. Moreover, all four
factors in the last column of Table~\ref{tab:equal} have positive degree
in $z$, so $p(0)$ is the top left entry of $A_{1} - A_{2}$.

For $|z| = 1$, the conjugate of each entry of $\bv$ is its reciprocal,
so the diagonal terms of $\overline{\bv}^{T}A\bv$ sum to $\tr(A)$.
Since the entries of $\bv$ are distinct monomials in the three
independent variables, no off-diagonal term is constant before
substitution.

We check that, in the sum of the off-diagonal terms, all Laurent
monomials having both positive and negative exponents cancel.
In row~2, we also check that the coefficient of
$\left( X^{2}/Y \right)^{r}$ is zero for every nonzero integer $r$.
Thus, even when $k = 3j$, each remaining off-diagonal term is a
constant multiple of a nonzero power of $z$ after substitution.
Hence
\[
\frac{1}{2\pi} \int_{-\pi}^{\pi}
\overline{\bv\left( e^{i\theta} \right)}^{T} A \bv\left( e^{i\theta} \right)\,d\theta
= \tr(A).
\]

As in the proof of Lemma~\ref{lem:early-reduction}, the left-hand side
of \eqref{eq:LHS1} is therefore at most
\[
\frac{\tr(A)}{\left| C_{0} \right|} \leq 0.7164 < \frac{1}{1.3957}.
\]
Thus all three cases are excluded by the argument following \eqref{eq:LHS1}.

The PARI/GP program \verb!Flammang_Section_4.gp! uses a numerical
search to find the matrices for each row of Table~\ref{tab:equal}
and exact arithmetic to verify positive definiteness and the required
identities, cancellations and inequalities. Run \verb!check_section_4()!
for all three rows or, for example, \verb!check_section_4_row(1)!
for row~1.
\end{proof}

\section{Proofs of the main results}
\label{sec:proofs}

\begin{proof}[Proof of Proposition~\ref{prop:objective}]
Choose $Q$ from $P$ and its reciprocal as at the beginning of Section~\ref{sec:first}.
With the coefficients and indices referring to $f_{Q}$, we have $k \neq 2j$ and
$a_{2j}$ even by our choice of $Q$, and $\left| a_{j} \right|=\left| a_{k} \right|=1$
by Lemmas~\ref{lem:blaschke} and \ref{lem:second-coefficient}. If $f_{Q} \neq f_{T_{Q}}$,
let $N$ be the degree of their first differing term. Lemma~\ref{lem:compare-early}
excludes $N\leq j+k$, and Lemma~\ref{lem:compare-late} excludes $N>j+k$. Thus
$f_{Q}=f_{T_{Q}}$. By \eqref{eq:trinquot}, the third nonzero term of positive degree
is $a_{j}a_{k}z^{j+k}$.
\end{proof}

\begin{proof}[Proof of Theorem~\ref{thm:flammang}]
Put $d = \deg P$ and choose $Q$ as in Proposition~\ref{prop:objective}. By
\eqref{eq:f}, $f_{-Q} = f_{Q}$, so we may normalise $Q$ to be monic. Since
$P(0) = \pm 1$, we then have $Q(z) = P(z)$ or $Q(z) = P(0)z^{d}P(1/z)$.

Put $n = j + k$ and let
\begin{equation}
\label{eq:gcd}
C(z) = \gcd \left( T_{Q}(z), z^{n}T_{Q}(1/z) \right),
\end{equation}
where the gcd is monic. Since $Q$ is irreducible and non-reciprocal, $Q(z)$ and
$z^{d}Q(1/z)$ are relatively prime. Thus, on reducing both sides of \eqref{eq:objective}
to lowest terms and making the numerators monic, we obtain $Q = T_{Q}/C$.

Put $g = \gcd\left( j, k \right)$. Both polynomials in \eqref{eq:gcd}
belong to $\bbQ\left[ z^{g} \right]$, so the Euclidean algorithm gives
$C \in \bbQ\left[ z^{g} \right]$. By \eqref{eq:T},
\begin{equation}
\label{eq:cyclo}
z^{n}T_{Q}(1/z) - T_{Q}(0)T_{Q}(z) = -a_{k}z^{j}\left( z^{n-2j} - T_{Q}(0) \right).
\end{equation}
Since $C(0) \neq 0$, we have $z^{k-j} \equiv -a_{j}a_{k} \pmod{C}$.
Substituting in $T_{Q}(z) \equiv 0 \pmod{C}$ gives
$z^{2j} + a_{j}z^{j} + 1 \equiv 0 \pmod{C}$, whence
$z^{3j} \equiv a_{j} \pmod{C}$. As $g = \gcd\left( j, k-j \right)$
and $z$ is invertible modulo $C$, B\'ezout's identity gives
$z^{3g} \equiv \pm 1 \pmod{C}$.

In $\bbQ \left[ z^{g} \right]$, each of $z^{3g} \pm 1$ has one linear factor and
one irreducible quadratic factor. Since $T_{Q}$ does not vanish when $z^{g}=\pm 1$,
we obtain
\begin{equation}
\label{eq:C}
C(z) \in \left\{ 1, \Phi_{3}\left( z^{g} \right), \Phi_{6}\left( z^{g} \right) \right\}.
\end{equation}
Take $C_{P} = C$. By \eqref{eq:C}, we have $C(0) = 1$ and
$z^{\deg C}C(1/z) = C(z)$. Thus
$P(0) = Q(0) = T_{Q}(0) = -a_{j}a_{k}$.

If $Q = P$, then $PC_{P} = T_{Q}$. Otherwise, taking reciprocals in
$QC = T_{Q}$ and multiplying by $P(0)$ gives
\[
P(z)C_{P}(z) = P(0)z^{n}T_{Q}(1/z) = z^{n} + a_{j}z^{k} - a_{j}a_{k}.
\]
Since $\gcd(n,j) = \gcd(n, k)=g$, both trinomials have the required form.
\end{proof}

\begin{proof}[Proof of Conjecture~\ref{conj:1.2}]
Since $M(P) < \rho < \mu$, Theorem~\ref{thm:flammang} applies.
With the notation of that theorem, both $PC_{P}$ and $C_{P}$ belong
to $\bbZ\left[ z^{g} \right]$. Since $C_{P}$ is monic, polynomial
division in $z^{g}$ gives $P \in \bbZ\left[ z^{g} \right]$.
Thus $g = 1$ by hypothesis, so
$C_{P} \in \left\{ 1, \Phi_{3}(z), \Phi_{6}(z) \right\}$,
as required.
\end{proof}

\begin{proof}[Proof of optimality]
For any trinomial $T$ of height~$1$, Jensen's formula, the concavity
of the logarithm and Parseval's identity give $M(T) \leq \sqrt{3}$.
We may assume that $T$ is monic with nonzero constant term: a monomial
factor can be removed without affecting the Mahler measure or divisibility
by $P_{0}$. Since $M\left( z^{3} - z - 1 \right)^{2} > (33/25)^{2} > \sqrt{3}$,
Smyth's theorem implies that $T$ has at most
one non-reciprocal irreducible factor, counted with multiplicity.

Suppose that $P_{0}$ divides $T$. Then every irreducible factor of
$T/P_{0}$ is reciprocal, so $T/P_{0}$ is reciprocal and
$f_{T} = f_{P_{0}}$ by \eqref{eq:f}. A reciprocal polynomial of odd
degree vanishes at $1$ or $-1$, whereas $T(1)$ and $T(-1)$ are both
odd. Hence $T/P_{0}$ has even degree, so $T$ has odd degree since
$\deg P_{0} = 7$.

Since $\deg T$ is odd, we may replace $T$ by its monic reciprocal if
necessary so that its middle exponent $j$ satisfies $2j<\deg T$.
Putting $k=\deg T-j$, we can then write $T$ in the form \eqref{eq:T}
with $j<k$. Since this replacement inverts $f_{T}$, we
now have $f_{T}=f_{P_{0}}$ or $f_{T}=1/f_{P_{0}}$. By \eqref{eq:trinquot}, the
first two positive exponents with nonzero
coefficients in $f_{T}$ are $j$ and $k$. The expansions of $f_{P_{0}}$
and $1/f_{P_{0}}$ in the proof of Lemma~\ref{lem:degree7} therefore
give $j = 3$ and $k = 5$. Hence $\deg T = j + k = 8$, contradicting
the fact that $T$ has odd degree.
\end{proof}

\begin{proof}[Proof of Corollary~\ref{cor:spectrum}]
Since $\mu < 2$, every element of $L_{0}^{(I)} \cap (1, \mu)$ can be written
as $M(P)$ with $P$ as in Theorem~\ref{thm:flammang}. In the notation
of its proof, $M(P) = M(Q) = M\left( T_{Q} \right)$, since taking
reciprocals preserves Mahler measure and $M(C) = 1$ by \eqref{eq:C}.
By \eqref{eq:T}, the degree of $T_{Q}$ is $j + k > 2j$ and its middle
exponent is $j$. Dividing $j + k$ and $j$ by their gcd preserves this
inequality and leaves the Mahler measure unchanged.

Conversely, let $T(z) = z^{n} \pm z^{k} \pm 1$ with $n > 2k > 0$.
Since $T$ is non-reciprocal, it has a non-reciprocal irreducible
factor $P$. By the first paragraph of the proof of optimality, every
irreducible factor of $T/P$ is reciprocal. Each such factor also divides
$z^{n}T(1/z)$, so by the calculation in \eqref{eq:cyclo} it divides
$z^{n-2k} - T(0)$ and is therefore cyclotomic.
Hence $M(T) = M(P) \in L_{0}^{(I)}$.

Suppose now that $\gcd\left( n, k \right) = 1$. If $n$ is odd, we may
replace $T(z)$ by $-T(-z)$ if necessary to make the constant term $1$.
If $n$ is even, then $k$ is odd, so we may replace $T(z)$ by $T(-z)$
if necessary to make the two non-leading coefficients equal.
These substitutions preserve Mahler measure and give the three families
in the corollary (see \cite[Section~2.1]{Voutier}). Theorem~1.5 of
\cite{Voutier} gives the stated congruence conditions.

Suppose that a sequence of distinct elements of $L_{0}^{(I)}$ converges to
a number less than $\mu$. By the first assertion, all but finitely many
terms are of the form $M\left( z^{n} \pm z^{k} \pm 1 \right)$, with
$n > 2k > 0$ and $\gcd\left( n, k \right) = 1$. Since there are only
finitely many such trinomials of bounded degree, $n$ tends to infinity.
Passing to a subsequence, we may assume that both signs are fixed.

Every integer solution of $an + bk = 0$ is an integer multiple of
$\left( k, -n \right)$, so
\[
\min_{\substack{(a,b) \in \bbZ^{2} \setminus \{(0,0)\}\\ an + bk = 0}}
\max\left\{ \left| a \right|, \left| b \right| \right\} = n.
\]
By the Boyd--Lawton theorem \cite[Theorem~2]{Lawton}, the subsequence
therefore converges to $M\left( x \pm y \pm 1 \right) = \rho$, since
changing the signs of the variables and multiplying the polynomial
by $-1$ preserve Mahler measure. Hence the original sequence also
converges to $\rho$.

Taking $k = 1$ in the first row of the table in the corollary, we obtain
\[
M\left( z^{n} + z + 1 \right) \in L_{0}^{(I)} \cap (1, \rho)
\qquad \left( n > 2,\ n \equiv 2 \pmod{3} \right).
\]

By Boyd \cite[p.~458, equation~(16)]{Boyd}, these Mahler measures tend to $\rho$
as $n$ tends to infinity. Since these Mahler measures are all strictly less than
$\rho$, infinitely many of them are distinct. Hence $\rho$ is a limit point of
$L_{0}^{(I)}$.
\end{proof}

\begin{proof}[Proof of Corollary~\ref{cor:lehmer-boyd}]
Let $F$ be a non-reciprocal integer polynomial with $M(F)<\rho$. Then $F$ has a
non-reciprocal irreducible factor $P$. Write $F=PR$. By Smyth's result,
$M(P) \geq \theta_{0}$. If $M(R) \neq 1$, then, by hypothesis,
$M(F) = M(P)M(R) \geq \theta_{0}c\geq\rho$,
a contradiction. Hence $M(F)=M(P)$ and therefore
$L_{0}\cap(1,\rho) = L_{0}^{(I)} \cap (1,\rho)$.
The result now follows from Corollary~\ref{cor:spectrum} and
$L_{0}^{(I)} \subseteq L_{0}$.
\end{proof}

\end{document}